\documentclass[preprint,11pt,times]{elsarticle}
\usepackage{graphicx}%
\usepackage{multirow}%
\usepackage{amsmath,amssymb,amsfonts}%
\usepackage{amsthm}%
\usepackage{mathrsfs}%
\usepackage[title]{appendix}%
\usepackage{xcolor}%
\usepackage{textcomp}%
\usepackage{manyfoot}%
\usepackage{booktabs}%
\usepackage{algorithm}%
\usepackage{algorithmicx}%
\usepackage{algpseudocode}%
\usepackage{listings}%
\usepackage{tikz}
\usetikzlibrary{arrows.meta}
\usepackage{geometry}
\usepackage{setspace}
\usepackage[colorlinks,linkcolor=blue,anchorcolor=blue,citecolor=blue]{hyperref}
\theoremstyle{plain}
\newtheorem{theorem}{Theorem}[section]

\newtheorem{lemma}[theorem]{Lemma}
\newtheorem{corollary}[theorem]{Corollary}

\theoremstyle{definition}

\newtheorem{example}{Example}[section]

\theoremstyle{remark}
\newtheorem{remark}{Remark}[section]
\numberwithin{equation}{section}

\begin{document}

\begin{frontmatter}

\title{Frequently Hypercyclic Backward Shifts on Lattice Graphs}

\author[1]{Xiang Chen\corref{cor1}}
\ead{2020233018@tju.edu.cn}

\author[1]{Jun-ting Dong}
\ead{djt@tju.edu.cn}

\author[1]{Ze-hua Zhou}
\ead{zhzhou@tju.edu.cn}

\affiliation[1]{organization={School of Mathematics, Tianjin University},
	city={Tianjin}, postcode={300350}, country={P. R. China}}

\cortext[cor1]{Corresponding author.}

\begin{abstract}
We study frequent and upper frequent hypercyclicity, as well as chaos,
for backward shifts on finite-width directed lattice graphs. For the
bilateral lattice on weighted \(\ell^p\)-spaces, we prove that the shift
is frequently hypercyclic if and only if it is upper frequently
hypercyclic if and only if it is chaotic, and that these properties are
equivalent to an explicit row-dependent polynomial moment condition for
the weights. A model class of weights shows that mixing need not imply
upper frequent hypercyclicity at the critical exponent. For the
bilateral and unilateral lattices on weighted \(c_0\)-spaces, we obtain
necessary and sufficient characterizations through families of
density-positive separated return sets and moving-window weight
estimates. Finally, examples on two-row and width-dependent lattices
show that the coupling between rows can destroy chaos or frequent
hypercyclicity even when every uncoupled row shift has the corresponding
strong dynamical property.
\end{abstract}

\begin{keyword}
Backward shift \sep lattice graph \sep frequent hypercyclicity
\sep upper frequent hypercyclicity \sep chaos
\MSC[2020]{47A16 \sep 47B37 \sep 05C20}
\end{keyword}

\end{frontmatter}

\section{Introduction}

Linear dynamics studies the asymptotic behaviour of orbits of continuous
linear operators; see \cite{BM,CC} for systematic accounts. Recall that
a bounded operator \(T\) on a separable Banach space is
\emph{hypercyclic} if some orbit is dense. \emph{Frequent
hypercyclicity} requires, in addition, that returns to every nonempty
open set occur with positive lower density; replacing lower by upper
density gives \emph{upper frequent hypercyclicity}. The operator is
\emph{chaotic} if it is hypercyclic and its periodic points are dense.

Frequent hypercyclicity was introduced by Bayart and Grivaux \cite{BG}.
The Frequent Hypercyclicity Criterion was subsequently refined in
\cite{BGE07,BGE18}, while \cite{GER16,BGLMP22} survey related recurrence
notions and open problems. For scalar bilateral shifts, the
difference-set method of Bayart and Ruzsa \cite{BR} yields sharp
summability conditions \cite{GER19}; the interaction with chaos is
treated in \cite{MENET17,CGM21}. These results exploit the fact that a
sequence has only one direction and hence only one path between two
positions. A lattice destroys this uniqueness.

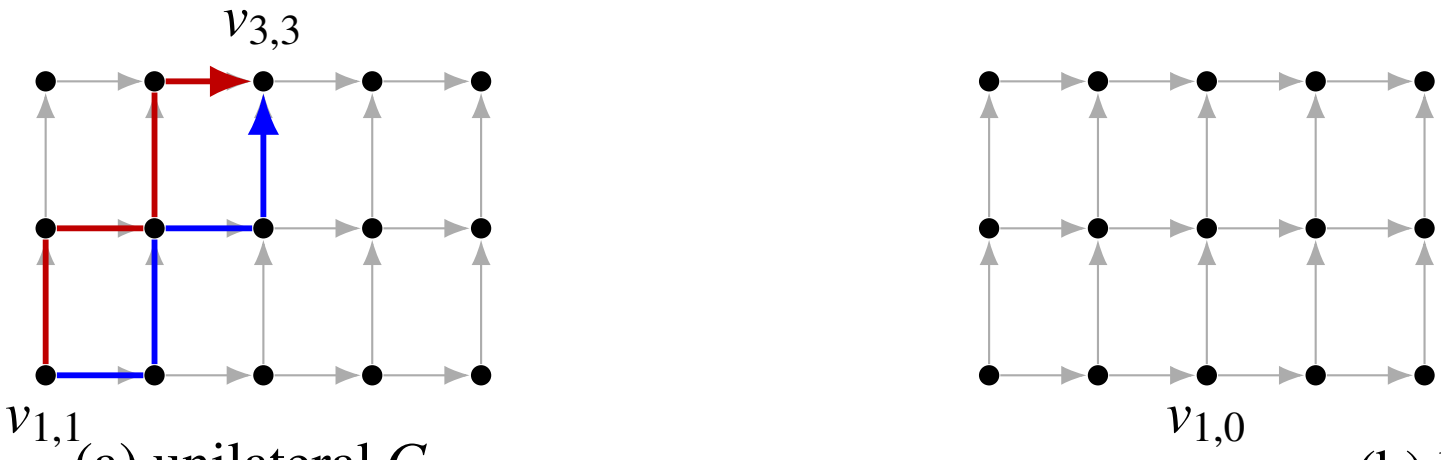
\begin{figure}[t]
	\centering
	\begin{tikzpicture}[x=0.72cm,y=0.72cm,>=Latex,line width=.4pt,
		dot/.style={circle,fill=black,inner sep=1.35pt}]
		\begin{scope}
			\foreach \i/\y in {1/0,2/1.35,3/2.7}
				\foreach \j in {1,...,5}
					\node[dot] (L\i\j) at (\j,\y) {};
			\foreach \i/\y in {1/0,2/1.35,3/2.7}
				\foreach \j in {1,...,4}
					\draw[->,gray!65] (L\i\j)--(L\i\the\numexpr\j+1\relax);
			\foreach \i/\y in {1/0,2/1.35}
				\foreach \j in {1,...,5}
					\draw[->,gray!65] (L\i\j)--(L\the\numexpr\i+1\relax\j);
			\draw[->,blue,line width=1.1pt]
				(L11)--(L12)--(L22)--(L23)--(L33);
			\draw[->,red!75!black,line width=1.1pt]
				(L11)--(L21)--(L22)--(L32)--(L33);
			\node[below=2pt] at (L11) {\(v_{1,1}\)};
			\node[above=2pt] at (L33) {\(v_{3,3}\)};
			\node at (3,-0.85) {(a) unilateral \(G_3\)};
		\end{scope}
		\begin{scope}[xshift=8.4cm]
			\foreach \i/\y in {1/0,2/1.35,3/2.7}
				\foreach \k/\j in {1/-2,2/-1,3/0,4/1,5/2}
					\node[dot] (R\i\k) at (\j,\y) {};
			\foreach \i/\y in {1/0,2/1.35,3/2.7}
				\foreach \k in {1,...,4}
					\draw[->,gray!65]
						(R\i\k)--(R\i\the\numexpr\k+1\relax);
			\foreach \i/\y in {1/0,2/1.35}
				\foreach \k in {1,...,5}
					\draw[->,gray!65]
						(R\i\k)--(R\the\numexpr\i+1\relax\k);
			\node[below=2pt] at (R13) {\(v_{1,0}\)};
			\node at (3,-0.85) {(b) bilateral \(\widetilde G_3\)};
		\end{scope}
	\end{tikzpicture}
	\caption{Unilateral and bilateral finite-width lattices. The two
	coloured paths in (a) are distinct paths from \(v_{1,1}\) to
	\(v_{3,3}\).}
	\label{fig:lattices}
\end{figure}

For \(m\in\mathbb N\), the unilateral and bilateral finite-width lattice
graphs \(G_m\) and \(\widetilde G_m\) have vertex sets
\(V_m=[1,m]\times\mathbb N\) and
\(\widetilde V_m=[1,m]\times\mathbb Z\). Every vertex \(v_{i,j}\)
has a right neighbour \(v_{i,j+1}\) and, when \(i<m\), an upper
neighbour \(v_{i+1,j}\). Thus two vertices may be joined by many
different directed paths; see Figure~\ref{fig:lattices}. Weighted
\(\ell^p\)- and \(c_0\)-spaces on these graphs and the corresponding
backward shift \(B\) are defined in Section~2. All shifts are assumed
to be bounded.

For scalar weighted shifts, hypercyclicity and chaos were characterized
by Salas \cite{CRS} and Grosse-Erdmann \cite{GER00}. The theory was
extended to directed trees by Jab{\l}o{\'n}ski, Jung and Stochel
\cite{CKS} and by Grosse-Erdmann and Papathanasiou \cite{CX}.  The
chaotic case was characterized by Grosse-Erdmann and Papathanasiou in
\cite{GP24}; related shift problems on tree spaces appear in
\cite{CR,KR}, while Li--Yorke and distributional chaos on directed
trees are studied in \cite{KJCK26}.
Baranov, Lishanskii and Papathanasiou \cite{BLP} initiated the study
of lattice shifts and characterized ordinary hypercyclicity and weak
mixing for finite-width lattices. The operator-weighted framework of
Menet and Papathanasiou \cite{MP} is also adapted to product
structures.

The central new feature is the polynomial multiplicity of paths. On
\(\mathbb Z\), a bilateral shift has no such multiplicity, and the
frequent hypercyclicity condition is simply
\(\sum_{n\geq1}(|\mu_n|^p+|\mu_{-n}|^p)<\infty\). This is exactly
condition \eqref{eq:intro-main-lp} below when \(m=1\). For a lattice,
there are asymptotically \(n^{m-i}/(m-i)!\) paths from row \(i\) to
the bottom row after \(n\) steps. Consequently, the weights must obey
the stronger row-dependent moment condition
\(\sum n^{p(m-i)}|\mu_{i,\pm n}|^p<\infty\). Ordinary
hypercyclicity can be detected along sparse sequences, whereas
frequent recurrence forces this summability along full tails. The
second novelty is the \(c_0\)-criterion: because no \(\ell^p\)-moment
is available, it is expressed through separated return sets and
moving-window estimates. The unilateral graph is the positive half of
the figure; the same proof gives the one-sided \(\ell^p\)-condition in
Corollary~\ref{cor:unilateral-lp}, and the corresponding \(c_0\)-case
is Theorem~\ref{thm:c0-unilateral-frequent-hypercyclicity}.

For the bilateral lattice on \(\ell^p\), the main result states that
frequent hypercyclicity, upper frequent hypercyclicity and chaos are
equivalent, and that each is equivalent to
\begin{equation}\label{eq:intro-main-lp}
\sum_{n=1}^{\infty}n^{p(m-i)}
\bigl(|\mu_{i,n}|^p+|\mu_{i,-n}|^p\bigr)<\infty,
\qquad 1\leq i\leq m.
\end{equation}
For model weights \(\mu_{i,j}^{(a)}=(1+|j|)^{-a}\), the critical
exponent is \(m-1+1/p\): mixing holds precisely when
\(a>m-1\), while frequent hypercyclicity and chaos require
\(a>m-1+1/p\). Thus mixing does not imply frequent hypercyclicity in
the critical interval. In the \(c_0\)-setting, the \(\ell^p\)-moment
condition is replaced by density-positive separated return sets
\((A_p)\), together with moving-window and difference estimates. These
four conditions respectively provide recurrences, prevent block
overlap, enforce decay at infinity, and control interactions between
different return blocks.

The last part of the paper shows that coupling cannot be inferred from
the individual rows: each row may be chaotic and frequently
hypercyclic while the coupled shift is only upper frequently
hypercyclic, or even fails to be hypercyclic as the width grows.
Section~2 contains the definitions and general tools. Section~3
contains the main theorems, the unilateral corollary, and the
coupling examples.

Throughout the paper, the same letter \(C\) denotes a positive constant
which may change from line to line but is independent of the essential
quantities. We write \(A\lesssim B\) if there exists an absolute
constant \(C>0\) such that \(A\leq CB\), and \(A\simeq B\) if both
\(A\lesssim B\) and \(B\lesssim A\).

\section{Preliminaries}
\subsection{Lattice graphs and weighted spaces}

Let \(\mathbb N=\{1,2,\ldots\}\) and
\(\mathbb N_0=\{0,1,2,\ldots\}\). For \(m\in\mathbb N\), put
\[
V_m=[1,m]\times\mathbb N,
\qquad
\widetilde V_m=[1,m]\times\mathbb Z,
\]
and write \(v_{i,j}=(i,j)\). The children of a vertex are
\[
\operatorname{Chi}(v_{i,j})
=
\{v_{i,j+1}\}\cup
\begin{cases}
\{v_{i+1,j}\}, & i<m,\\
\varnothing, & i=m.
\end{cases}
\]
The corresponding graphs are denoted by \(G_m\) and
\(\widetilde G_m\). For a non-zero scalar weight
\(\mu=(\mu_{i,j})\), \(1\leq p<\infty\), and \(V=V_m\) or
\(\widetilde V_m\), define
\[
\ell^p(V,\mu)
=
\left\{
f:V\to\mathbb C:
\sum_{v\in V}|\mu_vf(v)|^p<\infty
\right\},
\]
and define \(c_0(V,\mu)\) with the usual vanishing condition and norm
\(\|f\|_{c_0(V,\mu)}=\sup_{v\in V}|\mu_vf(v)|\). The backward shift is
\[
(Bf)(v)=\sum_{u\in\operatorname{Chi}(v)}f(u),
\qquad v\in V.
\]
All shifts are assumed to be bounded. For these lattices this is
equivalent to the existence of \(C>0\) such that
\[
|\mu_{i,j}|\leq C|\mu_{i,j+1}|,
\qquad
|\mu_{i,j}|\leq C|\mu_{i+1,j}|
\quad(i<m),
\]
whenever the relevant vertices belong to the graph.

\subsection{Density and frequent hypercyclicity}

For a set \(A\subseteq\mathbb N_0\), write
\[
\underline{\operatorname{dens}}(A)
=
\liminf_{N\to\infty}
\frac{\#(A\cap[0,N])}{N+1},
\qquad
\overline{\operatorname{dens}}(A)
=
\limsup_{N\to\infty}
\frac{\#(A\cap[0,N])}{N+1}.
\]
A bounded operator \(T\) on a separable Banach space \(Y\) is
\emph{frequently hypercyclic} if there exists \(x\in Y\) such that
\[
\underline{\operatorname{dens}}
\{n\in\mathbb N_0:T^nx\in U\}>0
\]
for every nonempty open set \(U\subseteq Y\).
Replacing lower density by upper density gives the notion of
\emph{upper frequent hypercyclicity}.
The operator \(T\) is called \emph{chaotic} if it is hypercyclic
and its periodic points form a dense subset of \(Y\).

\subsection{General tools}

We use the following consequence of the difference-set argument of
Bayart and Ruzsa, together with the Frequent Hypercyclicity Criterion.

\begin{lemma}[Difference-set summability]
	\label{lem:fhc-difference-summability}
	Let \(A\subseteq\mathbb N_0\) have positive upper density, and let
	\((\alpha_k)_{k\in\mathbb Z}\) be nonnegative. Assume that some
	\(c>0\) satisfies
	\[
	\alpha_{k+1}\geq c\alpha_k,
	\qquad k\in\mathbb Z.
	\]
	If
	\[
	\sup_{n\in A}\sum_{t\in A}\alpha_{t-n}<\infty,
	\]
	then
	\[
	\sum_{k\in\mathbb Z}\alpha_k<\infty.
	\]
\end{lemma}

\begin{lemma}[Frequent Hypercyclicity Criterion]
	\label{lem:fhc-criterion}
	Let \(T\) be bounded on a separable Banach space \(Y\).
	Suppose that a dense linear subspace \(D\subseteq Y\) admits a
	linear map \(S:D\to D\) with \(TSx=x\) for \(x\in D\).
	If both
	\[
	\sum_{n=0}^{\infty}T^nx
	\quad\text{and}\quad
	\sum_{n=0}^{\infty}S^nx
	\]
	converge unconditionally in \(Y\) for every \(x\in D\), then
	\(T\) is frequently hypercyclic.
\end{lemma}

\begin{lemma}[Operator-weighted shifts]
	\label{lem:mp-upper-frequent-summability}
	Let \(1\leq p<\infty\), let \((E_k)_{k\in\mathbb Z}\) be Banach
	spaces, and let \(T_k:E_k\to E_{k-1}\) be bounded linear maps such
	that \(\mathcal B(u_k)=(T_{k+1}u_{k+1})_k\) is bounded on
	\(\ell^p((E_k)_{k\in\mathbb Z})\).
	Write \(T_{a,b}=T_{a+1}\cdots T_b\) for \(a<b\).
	If \(\mathcal B\) is upper frequently hypercyclic, then, for every
	\(k\in\mathbb Z\) and every nonempty open set \(U\subset E_k\),
	\[
	\sum_{n\geq1}
	\inf_{z\in T_{k,k+n}^{-1}(U)}\|z\|_{k+n}^p<\infty,
	\qquad
	\sum_{n\geq1}
	\inf_{z\in U}\|T_{k-n,k}z\|_{k-n}^p<\infty.
	\]
	Here \(T_{k,k+n}^{-1}(U)\) denotes the inverse image of \(U\).
\end{lemma}
\begin{proof}
	For frequent hypercyclicity this is \cite[Theorem~3.13]{MP}.
	Its proof constructs a return set \(A\) and a nonnegative sequence
	\((\alpha_r)_{r\in\mathbb Z}\) satisfying
	\[
	\alpha_r\geq C^{-p}\alpha_{r-1},
	\qquad
	\sup_{n\in A}\sum_{t\in A}\alpha_{t-n}<\infty,
	\qquad C=\max\{1,\|\mathcal B\|\}.
	\]
	Lemma~\ref{lem:fhc-difference-summability} only requires positive
	upper density of \(A\). Thus the same proof applies to upper
	frequent hypercyclicity. Hypercyclicity ensures that the relevant
	products have dense range, so the inverse images of nonempty open
	sets are nonempty.
\end{proof}

\section{Main results}
\subsection{Bilateral lattice on weighted \(\ell^p\)-spaces}

\begin{theorem}\label{thm:fhc-bilateral-lattice}
	Let \(m\in\mathbb N\), let
	\[
	\widetilde V_m
	=\{v_{i,j}:1\leq i\leq m,\ j\in\mathbb Z\},
	\]
	and let \(\mu=(\mu_{i,j})\) be a family of nonzero scalars.
	Consider
	\[
	X=\ell^p(\widetilde V_m,\mu),
	\qquad 1\leq p<\infty.
	\]
	Suppose that the backward shift \(B\) is bounded on \(X\).
	Then the following assertions are equivalent:
	\begin{enumerate}
		\item[\textnormal{(i)}]
		\(B\) is frequently hypercyclic;
		
		\item[\textnormal{(ii)}]
		\(B\) is upper frequently hypercyclic;
		
		\item[\textnormal{(iii)}]
		for every \(1\leq i\leq m\),
		\begin{equation}\label{eq:fhc-bilateral-summability}
			\sum_{n=1}^{\infty}n^{p(m-i)}
			\bigl(
			|\mu_{i,n}|^p+|\mu_{i,-n}|^p
			\bigr)<\infty;
		\end{equation}
		
		\item[\textnormal{(iv)}]
		\(B\) is chaotic.
	\end{enumerate}
\end{theorem}
\begin{proof}
	For \(n\geq1\) and \(1\leq i\leq m\),
	\[
	n^{p(m-i)}
	\leq(1+n)^{p(m-i)}
	\leq2^{p(m-i)}n^{p(m-i)}.
	\]
	Since the term at \(j=0\) is finite, condition
	\textnormal{(iii)} is equivalent to
	\begin{equation}\label{eq:fhc-bilateral-summability-all-integers}
		\sum_{j\in\mathbb Z}
		(1+|j|)^{p(m-i)}|\mu_{i,j}|^p<\infty,
		\qquad 1\leq i\leq m.
	\end{equation}
	We use this equivalent form below.
	
	The implication
	\(\mathrm{(i)}\Rightarrow\mathrm{(ii)}\) is immediate.
	We first show that either \textnormal{(ii)} or \textnormal{(iv)}
	implies \textnormal{(iii)}.
	Write \(e_{i,j}=e_{v_{i,j}}\).
	Testing \(B\) on coordinate vectors gives a constant \(C\geq1\)
	such that
	\begin{equation}\label{eq:fhc-horizontal-comparison}
		|\mu_{i,j}|\leq C|\mu_{i,j+1}|,
		\qquad
		1\leq i\leq m,\quad j\in\mathbb Z.
	\end{equation}
	
	Put
	\[
	a_m=\frac1{(m-1)!},
	\qquad
	c_m=\frac{a_m}{2},
	\qquad
	g=\sum_{j=-m}^{m}e_{m,j},
	\]
	and choose
	\[
	0<\delta<\frac{a_m}{2^{m+1}},
	\qquad
	N=\left\lceil\frac m\delta\right\rceil,
	\qquad
	0<\rho<\delta\mu_*,
	\]
	where
	\[
	\mu_*=
	\min_{\substack{1\leq i\leq m\\ |j|\leq m}}
	|\mu_{i,j}|>0.
	\]
	Here \(\lceil t\rceil\) is the least integer greater than or equal
	to \(t\). In particular, \(N>m\).
	
	Under \textnormal{(ii)}, choose an upper frequently hypercyclic
	vector \(x\). Under \textnormal{(iv)}, choose a periodic point
	\(x\in B_X(g,\rho)\), and let \(L\geq1\) satisfy \(B^Lx=x\).
	In either case, the set
	\[
	A=\{n\in\mathbb N_0:\|B^nx-g\|_X<\rho\}
	\]
	has positive upper density; in the periodic case,
	\(L\mathbb N_0\subseteq A\).
	Moreover,
	\begin{equation}\label{eq:fhc-window-approximation}
		|(B^nx-g)(v_{i,j})|<\delta,
		\qquad
		n\in A,\quad 1\leq i\leq m,\quad |j|\leq m.
	\end{equation}
	
	Fix \(n\in A\).
	Let \(t\in A\) satisfy \(d=t-n\geq N\).
	At the bottom row,
	\eqref{eq:fhc-window-approximation} gives
	\[
	|(B^nx)(v_{m,j+d})-1|<\delta,
	\qquad |j|\leq m.
	\]
	For \(1\leq\ell\leq m-1\) and \(-m+\ell\leq j\leq m\),
	the coordinate formula for \(B^d\) yields
	\[
	(B^nx)(v_{m-\ell,j+d})
	=
	(B^tx)(v_{m-\ell,j})
	-
	\sum_{k=1}^{\ell}\binom dk
	(B^nx)(v_{m-\ell+k,j+d-k}).
	\]
	Since \(d\geq N\geq m\),
	\[
	0\leq\frac{\binom dk}{d^k}\leq\frac1{k!}\leq1,
	\qquad
	0\leq\frac1{k!}-\frac{\binom dk}{d^k}\leq\frac1d,
	\qquad 0\leq k\leq m-1.
	\]
	Suppose inductively that
	\[
	\left|
	(B^nx)(v_{m-s,u+d})-\frac{(-1)^s}{s!}d^s
	\right|
	\leq2^s\delta d^s,
	\qquad
	0\leq s<\ell,\quad -m+s\leq u\leq m.
	\]
	Using
	\[
	-\sum_{k=1}^{\ell}
	\frac{(-1)^{\ell-k}}{k!(\ell-k)!}
	=
	\frac{(-1)^\ell}{\ell!},
	\]
	we obtain
	\[
	\begin{aligned}
		\frac1{d^\ell}
		\left|
		(B^nx)(v_{m-\ell,j+d})
		-\frac{(-1)^\ell}{\ell!}d^\ell
		\right|
		&\leq
		\frac{\delta}{d^\ell}
		+
		\delta\sum_{k=1}^{\ell}2^{\ell-k}
		+
		\frac{\ell}{d}\\
		&\leq
		\delta(2^\ell-1)+\frac m d
		\leq2^\ell\delta.
	\end{aligned}
	\]
	The shifted index satisfies
	\(-m+(\ell-k)\leq j-k\leq m\), so each induction step is valid.
	Thus, taking \(j=0\) and \(\ell=m-i\), we get
	\begin{equation}\label{eq:fhc-positive-lower}
		|(B^nx)(v_{i,d})|
		\geq
		d^\ell\left(\frac1{\ell!}-2^\ell\delta\right)
		\geq c_m d^\ell.
	\end{equation}
	
	Next, let \(t\in A\) satisfy \(d=n-t\geq N\).
	Put \(u=B^tx\), so that \(B^du=B^nx\). For \(\ell=m-i\),
	the coordinate formula for \(B^d\) gives
	\[
	(B^du)(v_{i,-d})
	=
	\sum_{r=0}^{\ell}\binom dr
	u(v_{i+r,-r}).
	\]
	All coordinates on the right belong to the fixed window.
	Consequently, \eqref{eq:fhc-window-approximation} gives
	\[
	\left|(B^du)(v_{i,-d})-\binom d\ell\right|
	\leq
	\delta\sum_{r=0}^{\ell}\binom dr
	\leq m\delta d^\ell.
	\]
	It follows that
	\begin{equation}\label{eq:fhc-negative-lower}
		\begin{aligned}
			|(B^du)(v_{i,-d})|
			&\geq
			d^\ell
			\left(\frac1{\ell!}-\frac1d-m\delta\right)\\
			&\geq
			d^\ell\bigl(a_m-(m+1)\delta\bigr)
			\geq c_m d^\ell,
		\end{aligned}
	\end{equation}
	where we used \(1/d\leq\delta\) and \(m+1\leq2^m\).
	
	For fixed \(i\), the vertices \(v_{i,t-n}\), as \(t\) varies,
	are distinct. Those with \(|t-n|\geq N\) lie outside
	\(\operatorname{supp}(g)\). Since \(B^nx=B^du\) and
	\(\|B^nx-g\|_X<\rho\),
	\eqref{eq:fhc-positive-lower} and
	\eqref{eq:fhc-negative-lower} imply
	\begin{equation}\label{eq:fhc-difference-bound}
		\sum_{\substack{t\in A\\ |t-n|\geq N}}
		|t-n|^{p(m-i)}|\mu_{i,t-n}|^p
		\leq\frac{\rho^p}{c_m^p},
		\qquad n\in A.
	\end{equation}
	
	Fix \(1\leq i\leq m\), put \(\ell=m-i\), and define
	\[
	\alpha_k=(1+|k|)^{p\ell}|\mu_{i,k}|^p,
	\qquad k\in\mathbb Z.
	\]
	By \eqref{eq:fhc-horizontal-comparison},
	\[
	\alpha_{k+1}\geq(2^\ell C)^{-p}\alpha_k,
	\qquad k\in\mathbb Z.
	\]
	Moreover, \eqref{eq:fhc-difference-bound} yields
	\[
	\sup_{n\in A}\sum_{t\in A}\alpha_{t-n}
	\leq
	2^{p\ell}\frac{\rho^p}{c_m^p}
	+
	\sum_{|k|<N}\alpha_k
	<\infty.
	\]
	Lemma~\ref{lem:fhc-difference-summability} therefore gives
	\[
	\sum_{k\in\mathbb Z}\alpha_k<\infty.
	\]
	Since \(i\) was arbitrary, \textnormal{(iii)} follows.
	
	We now prove
	\(\mathrm{(iii)}\Rightarrow\mathrm{(i)}\).
	Put \(D=c_{00}(\widetilde V_m)\) and set \(e_{i,j}=0\)
	when \(i\notin\{1,\ldots,m\}\).
	Define \(S:D\to D\) linearly by
	\[
	Se_{i,j}
	=
	\sum_{r=0}^{i-1}(-1)^r e_{i-r,j+1+r}.
	\]
	Cancellation of consecutive terms gives \(BS=I\) on \(D\).
	Using
	\[
	\sum_{r=0}^{u}\binom{n+r-1}{r}
	=
	\binom{n+u}{u},
	\]
	an induction on \(n\) gives
	\begin{equation}\label{eq:fhc-powers-right-inverse}
		S^ne_{i,j}
		=
		\sum_{r=0}^{i-1}(-1)^r
		\binom{n+r-1}{r}e_{i-r,j+n+r},
		\qquad n\geq1.
	\end{equation}
	Also,
	\begin{equation}\label{eq:fhc-bilateral-iterate}
		B^ne_{i,j}
		=
		\sum_{r=0}^{i-1}\binom nr e_{i-r,j-n+r},
		\qquad n\geq1,
	\end{equation}
	where \(\binom nr=0\) for \(r>n\).
	
	Fix \(e_{i,j}\) and \(0\leq r\leq i-1\), and put \(s=i-r\).
	Since \(r\leq m-s\) and
	\[
	n^{pr}
	\leq
	(1+|j+r|)^{pr}
	(1+|j\pm n+r|)^{p(m-s)},
	\]
	condition \eqref{eq:fhc-bilateral-summability-all-integers} implies
	\[
	\sum_{n=1}^{\infty}n^{pr}
	\bigl(
	|\mu_{s,j+n+r}|^p+
	|\mu_{s,j-n+r}|^p
	\bigr)
	<\infty.
	\]
	Using
	\[
	\binom nr\leq n^r,
	\qquad
	\binom{n+r-1}{r}\leq n^r,
	\]
	in \eqref{eq:fhc-powers-right-inverse} and
	\eqref{eq:fhc-bilateral-iterate}, we obtain
	\[
	\sum_{n=1}^{\infty}
	\bigl(
	\|S^ne_{i,j}\|_X^p+
	\|B^ne_{i,j}\|_X^p
	\bigr)
	<\infty.
	\]
	For this fixed basis vector, the supports of \(S^ne_{i,j}\)
	are pairwise disjoint as \(n\) varies; the same holds for
	\(B^ne_{i,j}\). Both corresponding series therefore converge
	unconditionally in \(X\). By linearity, this holds for every
	\(f\in D\); thus both series
	\begin{equation}\label{eq:fhc-unconditional-series}
		\sum_{n=0}^{\infty}B^nf
		\quad\text{and}\quad
		\sum_{n=0}^{\infty}S^nf
	\end{equation}
	converge unconditionally for every \(f\in D\).
	Since \(D\) is dense and \(BS=I\) on \(D\),
	Lemma~\ref{lem:fhc-criterion} shows that \(B\) is frequently
	hypercyclic.
	
	Finally, we prove
	\(\mathrm{(iii)}\Rightarrow\mathrm{(iv)}\).
	For \(f\in D\) and \(L\in\mathbb N\), define
	\begin{equation}\label{eq:fhc-periodic-approximation}
		z_L
		=
		f+\sum_{k=1}^{\infty}B^{kL}f
		+\sum_{k=1}^{\infty}S^{kL}f.
	\end{equation}
	These subseries converge by \eqref{eq:fhc-unconditional-series}.
	Since \(BS=I\) on \(D\) and \(S(D)\subseteq D\),
	\[
	B^LS^{kL}f=S^{(k-1)L}f,
	\qquad k\geq1.
	\]
	The boundedness of \(B^L\) therefore gives
	\[
	\begin{aligned}
		B^Lz_L
		&=
		B^Lf+\sum_{k=1}^{\infty}B^{(k+1)L}f
		+\sum_{k=1}^{\infty}S^{(k-1)L}f\\
		&=
		\sum_{k=1}^{\infty}B^{kL}f
		+f+\sum_{k=1}^{\infty}S^{kL}f
		=z_L.
	\end{aligned}
	\]
	Thus \(z_L\) is periodic. Moreover, unconditional convergence in
	\eqref{eq:fhc-unconditional-series} implies that
	\[
	\|z_L-f\|_X
	\leq
	\left\|\sum_{k=1}^{\infty}B^{kL}f\right\|_X
	+
	\left\|\sum_{k=1}^{\infty}S^{kL}f\right\|_X
	\longrightarrow0
	\qquad(L\to\infty),
	\]
	because both subseries use only indices at least \(L\).
	Since \(D\) is dense, the periodic points of \(B\) are dense in
	\(X\). Together with the hypercyclicity already obtained from
	\textnormal{(iii)}, this proves that \(B\) is chaotic.
\end{proof}

\begin{corollary}\label{cor:unilateral-lp}
	Let \(B\) be the bounded backward shift on
	\(X=\ell^p(V_m,\mu)\), \(1\leq p<\infty\). Then the following are
	equivalent: \(B\) is frequently hypercyclic; \(B\) is upper
	frequently hypercyclic; \(B\) is chaotic; and
	\begin{equation}\label{eq:fhc-unilateral-summability}
		\sum_{n=1}^{\infty}n^{p(m-i)}|\mu_{i,n}|^p<\infty,
		\qquad 1\leq i\leq m.
	\end{equation}
\end{corollary}
\begin{proof}
	The proof is the positive-half version of the proof of
	Theorem~\ref{thm:fhc-bilateral-lattice}. In the necessity, one uses
	the same finite target window and keeps only the terms with
	\(j+n\). In the sufficiency, the right inverse \(S\) and the
	formulas for \(S^n\), \(B^n\) are unchanged, except that no negative
	indices occur. The polynomial factors \(n^{m-i}\) and the
	summability condition \eqref{eq:fhc-unilateral-summability} are
	therefore identical.
\end{proof}

\begin{example}\label{ex:bilateral-polynomial-log-weights}
	Fix \(m\in\mathbb N\) and \(1\leq p<\infty\). For \(a\geq0\), let
	\[
	\mu_{i,j}^{(a)}=(1+|j|)^{-a},
	\qquad
	1\leq i\leq m,\quad j\in\mathbb Z,
	\]
	and let \(B_a\) be the backward shift on
	\(\ell^p(\widetilde V_m,\mu^{(a)})\).
	These operators are bounded, since the weights are independent
	of \(i\) and
	\[
	\frac{|\mu_{i,j}^{(a)}|}{|\mu_{i,j+1}^{(a)}|}
	=
	\left(\frac{1+|j+1|}{1+|j|}\right)^a
	\leq2^a.
	\]
	
	For every fixed \(v_{i,j}\in\widetilde V_m\),
	\[
	n^{m-i}
	\bigl(
	|\mu_{i,j+n}^{(a)}|+|\mu_{i,j-n}^{(a)}|
	\bigr)
	\sim 2n^{m-i-a}.
	\]
	Thus the hypercyclicity criterion of
	\cite[Theorem~2.2]{BLP} yields hypercyclicity when \(a>m-1\).
	For mixing, use the right inverse \(S\) from the proof of
	Theorem~\ref{thm:fhc-bilateral-lattice}. In the formulas for
	\(S^ne_{i,j}\), every nonzero coefficient is bounded by
	\(n^r\), where \(0\leq r\leq i-1\), and the corresponding
	weight at index \(j+n+r\) is at most \(Cn^{-a}\). Hence
	\[
	\|S^ne_{i,j}\|_{\ell^p(\widetilde V_m,\mu^{(a)})}
	\lesssim n^{i-1-a},
	\]
	and the same estimate holds for \(B^ne_{i,j}\). If \(a>m-1\),
	both quantities tend to zero for every compactly supported
	vector. The full-sequence hypercyclicity criterion therefore
	shows that \(B_a\) is mixing. Conversely, if \(B_a\) is
	hypercyclic, the display above forces \(a>m-1\). Thus
	\[
	B_a\text{ is hypercyclic}
	\quad\Longleftrightarrow\quad
	B_a\text{ is mixing}
	\quad\Longleftrightarrow\quad
	a>m-1.
	\]
	
	On the other hand,
	\[
	\sum_{j\in\mathbb Z}
	(1+|j|)^{p(m-i)}|\mu_{i,j}^{(a)}|^p
	=
	\sum_{j\in\mathbb Z}(1+|j|)^{p(m-i-a)}.
	\]
	These series converge for every \(1\leq i\leq m\) if and only if
	\(a>m-1+1/p\). Hence
	Theorem~\ref{thm:fhc-bilateral-lattice} gives
	\[
	\begin{aligned}
		B_a\text{ is frequently hypercyclic}
		&\Longleftrightarrow
		B_a\text{ is upper frequently hypercyclic}\\
		&\Longleftrightarrow
		B_a\text{ is chaotic}\\
		&\Longleftrightarrow
		a>m-1+\frac1p.
	\end{aligned}
	\]
	In particular, when
	\[
	m-1<a\leq m-1+\frac1p,
	\]
	the operator \(B_a\) is mixing but is neither upper frequently
	hypercyclic nor chaotic.
\end{example}
\begin{remark}\label{rem:relation-to-operator-weighted-shifts}
	Lemma~\ref{lem:mp-upper-frequent-summability} gives an alternative
	derivation of Theorem~\ref{thm:fhc-bilateral-lattice}.
	For \(k\in\mathbb Z\), equip \(E_k=\mathbb C^m\) with
	\[
	\|u\|_k^p=\sum_{i=1}^m|\mu_{i,k-i}u_i|^p,
	\qquad
	(\mathcal Uf)_k=(f(v_{i,k-i}))_{i=1}^m.
	\]
	Then \(\mathcal U\) is an isometric isomorphism onto
	\(\ell^p((E_k)_{k\in\mathbb Z})\), and
	\[
	(\mathcal UB\mathcal U^{-1}u)_k=Au_{k+1},
	\qquad A=I+N,\qquad Nu=(u_2,\ldots,u_m,0).
	\]
	The transfer matrix is constant, whereas the fibre norms vary with \(k\).
	For \(U_k=\{u:\|u-e_m\|_\infty<1/(4m)\}\), the identities
	\[
	(A^nu)_i=\sum_{r=0}^{m-i}\binom nr u_{i+r},
	\qquad
	(A^{-n}u)_i=\sum_{r=0}^{m-i}(-1)^r
	\binom{n+r-1}{r}u_{i+r}
	\]
	give \(\lvert(A^{\pm n}u)_i\rvert\ge c_m n^{m-i}\) uniformly on
	\(U_k\) for \(n\ge2m\).
	Indeed, the highest-degree coefficient comes from \(u_m\);
	the coordinate errors contribute at most one quarter of that
	coefficient, since the binomial coefficients increase with \(r\).
	Consequently,
	\[
	\inf_{u\in U_k}\|A^{\mp n}u\|_{k\pm n}^p
	\ge c_m^p\sum_{i=1}^m n^{p(m-i)}
	|\mu_{i,k\pm n-i}|^p.
	\]
	Applying the lemma and choosing \(k=i\) for each row proves
	\eqref{eq:fhc-bilateral-summability}.
	Conversely, that condition and the same binomial formulas give,
	for every \(k\) and \(u\in E_k\),
	\[
	\sum_{n\ge1}
	\bigl(\|A^{-n}u\|_{k+n}^p+\|A^nu\|_{k-n}^p\bigr)<\infty.
	\]
	Fixed shifts of the weight indices do not affect these polynomial
	moment conditions. These compatible complete orbits give chaos by
	\cite[Proposition~3.5]{MP}, and frequent hypercyclicity follows from
	\cite[Proposition~3.12]{MP}.
	Thus the theorem explicitly evaluates the general orbit conditions
	as row-dependent polynomial moments; the preceding direct proof
	provides a self-contained verification.
\end{remark}

\subsection{Bilateral lattice on weighted \(c_0\)-spaces}

We adapt the separated-return-time constructions of \cite{BR}
to finite-width lattice graphs. The resulting conditions involve
polynomially weighted coordinates on finite windows.

Throughout this subsection, let \(m\in\mathbb N\) be fixed,
with \(\mathbb N=\{1,2,\ldots\}\) and
\(\mathbb N_0=\{0,1,2,\ldots\}\).
For \(A\subseteq\mathbb N_0\), write
\[
\underline{\operatorname{dens}}(A)
=
\liminf_{N\to\infty}
\frac{\#(A\cap[0,N])}{N+1},
\qquad
\overline{\operatorname{dens}}(A)
=
\limsup_{N\to\infty}
\frac{\#(A\cap[0,N])}{N+1}.
\]
A bounded operator \(T\) on a separable Banach space \(X\) is
frequently hypercyclic if there exists \(x\in X\) such that
\[
\underline{\operatorname{dens}}
\{n\in\mathbb N_0:T^n x\in U\}>0
\]
for every nonempty open set \(U\subseteq X\).
Replacing lower density by upper density gives upper frequent
hypercyclicity. Put
\[
\gamma_m=\frac{1}{2^m(m-1)!}.
\]

We first treat the bilateral graph, following the form of
\cite[Theorem~12]{BR}.
Put
\[
\widetilde V_m
=
\{v_{i,j}:1\leq i\leq m,\ j\in\mathbb Z\}.
\]
Let \(\mu=(\mu_{i,j})_{v_{i,j}\in\widetilde V_m}\) be a family
of nonzero scalars, and set
\[
X_{\mathbb Z}=c_0(\widetilde V_m,\mu),
\qquad
\|f\|_{X_{\mathbb Z}}
=
\sup_{\substack{1\leq i\leq m\\j\in\mathbb Z}}
|\mu_{i,j}f(v_{i,j})|,
\]
where the weighted coordinates
\(\mu_{i,j}f(v_{i,j})\) vanish at infinity.
Assume that
\[
(Bf)(v_{i,j})
=
f(v_{i,j+1})+f(v_{i+1,j}),
\qquad
f(v_{m+1,j})=0,
\]
defines a bounded operator on \(X_{\mathbb Z}\).
Write \(e_{i,j}\) for the coordinate vector associated with \(v_{i,j}\).

For \(p\in\mathbb N\), define
\[
I_p=[-p-m,p+m]\cap\mathbb Z,
\qquad
J_p=[-p-2m,p+2m]\cap\mathbb Z,
\qquad
g_p=\sum_{j\in J_p}e_{m,j}.
\]

\begin{lemma}\label{lem:c0-bilateral-window-lower-bounds}
	Let \(p\in\mathbb N\), \(a>0\), and \(d\in\mathbb N\) with \(d\geq2m\).
	Assume that
	\[
	0<\delta\leq\frac{\gamma_ma}{m}.
	\]
	Then the following assertions hold.
	\begin{enumerate}
		\item[\textnormal{(a)}]
		If \(y\in X_{\mathbb Z}\) satisfies
		\[
		|(B^dy-ag_p)(v_{i,j})|\leq\delta,
		\qquad
		1\leq i\leq m,\quad j\in J_p,
		\]
		then
		\[
		|y(v_{i,j+d})|
		\geq\gamma_ma\,d^{m-i},
		\qquad
		1\leq i\leq m,\quad j\in I_p.
		\]
		
		\item[\textnormal{(b)}]
		If \(y\in X_{\mathbb Z}\) satisfies
		\[
		|(y-ag_p)(v_{i,j})|\leq\delta,
		\qquad
		1\leq i\leq m,\quad j\in J_p,
		\]
		then
		\[
		|(B^dy)(v_{i,j-d})|
		\geq\gamma_ma\,d^{m-i},
		\qquad
		1\leq i\leq m,\quad j\in I_p.
		\]
	\end{enumerate}
\end{lemma}

\begin{proof}
	Fix \(1\leq i\leq m\), put \(\ell=m-i\), and let \(j\in I_p\).
	The coordinate formula
	\[
	(B^dy)(v_{i,j})
	=
	\sum_{r=0}^{m-i}\binom dr y(v_{i+r,j+d-r})
	\]
	has the finite triangular inverse
	\[
	y(v_{i,j+d})
	=
	\sum_{r=0}^{\ell}
	(-1)^r\binom{d+r-1}{r}(B^dy)(v_{i+r,j-r}).
	\]
	Indeed, substitution of the first formula into the second
	gives the coefficients of
	\[
	(1+z)^{-d}(1+z)^d=1.
	\]
	Since \(j\in I_p\) and \(0\leq r\leq m-1\), all the
	indices \(j-r\) belong to \(J_p\).
	Under the hypothesis in \textnormal{(a)}, only the term \(r=\ell\)
	has a nonzero contribution from \(ag_p\). Consequently,
	\[
	\left|
	y(v_{i,j+d})
	-
	(-1)^\ell a\binom{d+\ell-1}{\ell}
	\right|
	\leq
	\delta\sum_{r=0}^{\ell}\binom{d+r-1}{r}
	\leq m\delta d^\ell.
	\]
	Here we used
	\(\binom{d+r-1}{r}\leq d^r\) and \(d\geq1\).
	Furthermore,
	\[
	\binom{d+\ell-1}{\ell}
	\geq\frac{d^\ell}{\ell!}
	\geq2\gamma_md^\ell.
	\]
	It follows that
	\[
	|y(v_{i,j+d})|
	\geq
	(2\gamma_ma-m\delta)d^\ell
	\geq\gamma_ma d^\ell,
	\]
	which proves \textnormal{(a)}.
	
	For \textnormal{(b)}, the coordinate formula gives
	\[
	(B^dy)(v_{i,j-d})
	=
	\sum_{r=0}^{\ell}\binom dr y(v_{i+r,j-r}).
	\]
	All the coordinates on the right belong to \(J_p\), and only
	\(r=\ell\) contributes to \(ag_p\). Thus
	\[
	\left|
	(B^dy)(v_{i,j-d})-a\binom d\ell
	\right|
	\leq
	\delta\sum_{r=0}^{\ell}\binom dr
	\leq m\delta d^\ell.
	\]
	Since \(d\geq2m\) and \(0\leq\ell\leq m-1\),
	\[
	\binom d\ell
	\geq\frac{d^\ell}{2^\ell\ell!}
	\geq2\gamma_md^\ell.
	\]
	The same subtraction estimate yields the asserted lower bound.
\end{proof}

\begin{theorem}\label{thm:c0-bilateral-frequent-hypercyclicity}
	Let \(B\) be the bounded backward shift on
	\(X_{\mathbb Z}=c_0(\widetilde V_m,\mu)\) defined above.
	Then \(B\) is frequently hypercyclic
	\textup{(respectively, upper frequently hypercyclic)}
	if and only if there exist sets
	\[
	A_p\subseteq\mathbb N,\qquad p\in\mathbb N,
	\]
	satisfying the following conditions:
	\begin{enumerate}
		\item[\textnormal{(a)}]
		For every \(p\geq1\),
		\[
		\underline{\operatorname{dens}}(A_p)>0
		\qquad
		\textup{(respectively,
			\(\overline{\operatorname{dens}}(A_p)>0\)).}
		\]
		
		\item[\textnormal{(b)}]
		Whenever \(n\in A_p\), \(t\in A_q\), and
		\((p,n)\ne(q,t)\),
		\[
		|n-t|>p+q+4m.
		\]
		
		\item[\textnormal{(c)}]
		For every \(p\geq1\),
		\[
		\lim_{\substack{n\to\infty\\n\in A_p}}
		\max_{\substack{1\leq i\leq m\\j\in I_p}}
		(1+n)^{m-i}|\mu_{i,j+n}|=0.
		\]
		
		\item[\textnormal{(d)}]
		For every \(p,q\geq1\), \(n\in A_p\), and \(t\in A_q\) with
		\(t\ne n\),
		\[
		\max_{\substack{1\leq i\leq m\\j\in I_q}}
		(1+|t-n|)^{m-i}|\mu_{i,j+t-n}|
		\leq2^{-p-q}.
		\]
	\end{enumerate}
\end{theorem}

\begin{proof}
	Put
	\[
	\Theta_p(k)
	=
	\max_{\substack{1\leq i\leq m\\j\in I_p}}
	(1+|k|)^{m-i}|\mu_{i,j+k}|,
	\qquad k\in\mathbb Z\setminus\{0\}.
	\]
	Throughout the proof, \(\operatorname{dens}_*\) denotes lower
	density in the frequent case and upper density in the upper
	frequent case.
	
	\smallskip
	\noindent\emph{Necessity.}
	Suppose first that \(x\in X_{\mathbb Z}\) is a corresponding
	hypercyclic vector. Set
	\[
	H_m=\frac{2^{m-1}}{\gamma_m},
	\qquad
	\mu_p^*
	=
	\min_{\substack{1\leq i\leq m\\j\in J_p}}
	|\mu_{i,j}|>0.
	\]
	We choose \(a_p>0\) and \(\rho_p>0\) recursively so that
	\begin{equation}\label{eq:c0-bilateral-target-parameters}
		a_p\geq H_m2^p,
		\qquad
		0<\rho_p<
		\min\left\{
		2^{-p},
		\frac{\gamma_ma_p\mu_p^*}{m},
		\frac{a_p\|g_p\|_{X_{\mathbb Z}}}{2}
		\right\},
	\end{equation}
	and the balls
	\[
	U_p=B_{X_{\mathbb Z}}(a_pg_p,\rho_p)
	\]
	satisfy
	\begin{equation}\label{eq:c0-bilateral-target-separation}
		B^dU_p\cap U_q
		=
		B^dU_q\cap U_p
		=
		\varnothing,
		\qquad
		p<q,\quad 0\leq d\leq p+q+4m.
	\end{equation}
	
	Here are the details of the recursive choice.
	Suppose that \(U_1,\ldots,U_{q-1}\) have already been chosen.
	Only finitely many pairs
	\[
	p<q,\qquad 0\leq d\leq p+q+4m
	\]
	must be considered.
	For every such pair, \(B^dg_q\ne0\): its coordinates in row \(m\)
	are equal to \(1\) at the indices in \(J_q-d\).
	Therefore, as \(a_q\to\infty\), both
	\[
	\|B^d(a_pg_p)-a_qg_q\|_{X_{\mathbb Z}}
	\quad\hbox{and}\quad
	\|B^d(a_qg_q)-a_pg_p\|_{X_{\mathbb Z}}
	\]
	tend to infinity.
	Choose \(a_q\geq H_m2^q\) sufficiently large that
	\[
	\begin{aligned}
		\|B^d(a_pg_p)-a_qg_q\|_{X_{\mathbb Z}}
		&>\|B^d\|\rho_p+1,\\
		\|B^d(a_qg_q)-a_pg_p\|_{X_{\mathbb Z}}
		&>\rho_p+1
	\end{aligned}
	\]
	for all these pairs.
	Next choose \(\rho_q>0\) sufficiently small to satisfy
	\eqref{eq:c0-bilateral-target-parameters} and
	\[
	\begin{aligned}
		\|B^d(a_pg_p)-a_qg_q\|_{X_{\mathbb Z}}
		&>\|B^d\|\rho_p+\rho_q,\\
		\|B^d(a_qg_q)-a_pg_p\|_{X_{\mathbb Z}}
		&>\|B^d\|\rho_q+\rho_p
	\end{aligned}
	\]
	for every pair.
	The triangle inequality then gives
	\eqref{eq:c0-bilateral-target-separation}.
	
	For \(p\geq1\), define
	\[
	H_p=\{n\in\mathbb N:B^nx\in U_p\}.
	\]
	By the choice of \(x\), \(\operatorname{dens}_*(H_p)>0\).
	Equation \eqref{eq:c0-bilateral-target-separation} implies
	\[
	|n-t|>p+q+4m,
	\qquad
	n\in H_p,\quad t\in H_q,\quad p\ne q.
	\]
	Write \(H_p=\{\tau_{p,1}<\tau_{p,2}<\cdots\}\), put
	\[
	L_p=2p+4m+1,
	\]
	and retain every \(L_p\)-th element.
	Delete finitely many initial elements so that the resulting set
	\(A_p\) is contained in \([2m,\infty)\).
	Counting retained elements gives
	\[
	\operatorname{dens}_*(A_p)
	=
	\frac{\operatorname{dens}_*(H_p)}{L_p}>0,
	\]
	and distinct elements of \(A_p\) differ by at least \(L_p\).
	Thus \textnormal{(a)} and \textnormal{(b)} hold.
	
	If \(t\in A_q\), then
	\[
	\|B^tx-a_qg_q\|_{X_{\mathbb Z}}<\rho_q.
	\]
	Consequently,
	\begin{equation}\label{eq:c0-bilateral-return-coordinate-bound}
		|(B^tx-a_qg_q)(v_{i,j})|
		<
		\delta_q,
		\qquad
		\delta_q=\frac{\rho_q}{\mu_q^*}
		<
		\frac{\gamma_ma_q}{m},
	\end{equation}
	for \(1\leq i\leq m\) and \(j\in J_q\).
	
	Fix \(n\in A_p\) and \(t\in A_q\) with \(t>n\).
	Set \(d=t-n\).
	Condition \textnormal{(b)} gives \(d>p+q+4m\), in particular
	\(d>2m\).
	Apply Lemma~\ref{lem:c0-bilateral-window-lower-bounds}\textnormal{(a)}
	to \(y=B^nx\), so that \(B^dy=B^tx\), using
	\eqref{eq:c0-bilateral-return-coordinate-bound}.
	We obtain
	\[
	|(B^nx)(v_{i,j+d})|
	\geq\gamma_ma_qd^{m-i},
	\qquad
	1\leq i\leq m,\quad j\in I_q.
	\]
	For \(j\in I_q\),
	\[
	j+d\geq-q-m+d>p+3m>p+2m,
	\]
	so these coordinates lie outside \(\operatorname{supp}(g_p)\).
	Since \(\|B^nx-a_pg_p\|_{X_{\mathbb Z}}<\rho_p\), it follows that
	\[
	d^{m-i}|\mu_{i,j+d}|
	<
	\frac{\rho_p}{\gamma_ma_q}.
	\]
	Using \((1+d)^{m-i}\leq2^{m-1}d^{m-i}\), we conclude that
	\begin{equation}\label{eq:c0-bilateral-positive-difference-control}
		\Theta_q(t-n)
		\leq H_m\frac{\rho_p}{a_q}
		\leq2^{-p-q}.
	\end{equation}
	
	Now fix \(n\in A_p\) and \(t\in A_q\) with \(t<n\).
	Set \(d=n-t\) and \(u=B^tx\).
	Apply Lemma~\ref{lem:c0-bilateral-window-lower-bounds}\textnormal{(b)}
	to \(u\), using \eqref{eq:c0-bilateral-return-coordinate-bound}.
	This yields
	\[
	|(B^nx)(v_{i,j-d})|
	=
	|(B^du)(v_{i,j-d})|
	\geq\gamma_ma_qd^{m-i},
	\qquad
	1\leq i\leq m,\quad j\in I_q.
	\]
	Since
	\[
	j-d\leq q+m-d<-p-3m<-p-2m,
	\]
	these coordinates also lie outside \(\operatorname{supp}(g_p)\).
	Hence
	\[
	d^{m-i}|\mu_{i,j-d}|
	<
	\frac{\rho_p}{\gamma_ma_q},
	\]
	and therefore
	\[
	\Theta_q(t-n)
	\leq H_m\frac{\rho_p}{a_q}
	\leq2^{-p-q}.
	\]
	Together with
	\eqref{eq:c0-bilateral-positive-difference-control},
	this proves \textnormal{(d)}.
	
	Finally, for \(n\in A_p\), apply
	Lemma~\ref{lem:c0-bilateral-window-lower-bounds}\textnormal{(a)}
	with \(y=x\), \(d=n\), and \(a=a_p\).
	We obtain
	\[
	\Theta_p(n)
	\leq
	\frac{H_m}{a_p}
	\max_{\substack{1\leq i\leq m\\j\in I_p}}
	|\mu_{i,j+n}x(v_{i,j+n})|.
	\]
	The maximum tends to zero as \(n\to\infty\), because
	\(I_p\) is finite and \(x\in c_0(\widetilde V_m,\mu)\).
	This proves \textnormal{(c)}.
	
	\smallskip
	\noindent\emph{Sufficiency.}
	Conversely, assume that \textnormal{(a)}--\textnormal{(d)} hold.
	Let
	\[
	D_{\mathbb Z}=c_{00}(\widetilde V_m).
	\]
	Choose a sequence \((y_p)_{p\geq1}\subseteq D_{\mathbb Z}\),
	every tail of which is dense in \(X_{\mathbb Z}\), such that
	\[
	\operatorname{supp}(y_p)
	\subseteq
	\{v_{i,j}:1\leq i\leq m,\ |j|\leq p\}
	\]
	and
	\begin{equation}\label{eq:c0-bilateral-dense-target-bound}
		C_p:=
		\sum_{v_{i,j}\in\operatorname{supp}(y_p)}
		i|y_p(v_{i,j})|
		\leq2^p.
	\end{equation}
	To obtain such a sequence, take a countable dense subset of
	\(D_{\mathbb Z}\), repeat each of its elements infinitely often,
	and place each occurrence at an index large enough to meet
	both displayed bounds.
	
	Define \(S:D_{\mathbb Z}\to D_{\mathbb Z}\) by
	\[
	Se_{i,j}
	=
	\sum_{r=0}^{i-1}(-1)^r e_{i-r,j+1+r}.
	\]
	Applying \(B\) to this finite sum makes adjacent terms cancel,
	so \(BS=I\) on \(D_{\mathbb Z}\).
	For \(n\geq1\), set \(R_n=S^n\).
	The identity
	\[
	\sum_{u=0}^{r}\binom{n+u-1}{u}
	=
	\binom{n+r}{r}
	\]
	gives, by induction,
	\begin{equation}\label{eq:c0-bilateral-right-inverse-powers}
		R_ne_{i,j}
		=
		\sum_{r=0}^{i-1}
		(-1)^r\binom{n+r-1}{r}e_{i-r,j+n+r}.
	\end{equation}
	In particular, \(B^nR_n=I\) on \(D_{\mathbb Z}\).
	The basis iterates of \(B\) are
	\begin{equation}\label{eq:c0-bilateral-basis-iterates}
		B^ne_{i,j}
		=
		\sum_{r=0}^{i-1}\binom nr e_{i-r,j-n+r},
	\end{equation}
	where \(\binom nr=0\) for \(r>n\).
	
	For \(k\geq1\), these formulas imply
	\begin{equation}\label{eq:c0-bilateral-block-estimates}
		\|R_ky_p\|_{X_{\mathbb Z}}\leq C_p\Theta_p(k),
		\qquad
		\|B^ky_p\|_{X_{\mathbb Z}}\leq C_p\Theta_p(-k).
	\end{equation}
	Indeed, if \(v_{i,j}\in\operatorname{supp}(y_p)\) and
	\(0\leq r\leq i-1\), then \(j+r\in I_p\).
	Moreover,
	\[
	\binom{k+r-1}{r}\leq k^r,\qquad
	\binom kr\leq k^r,\qquad
	r\leq m-(i-r).
	\]
	Thus the weighted norm of each basis-vector term in
	\eqref{eq:c0-bilateral-right-inverse-powers} is bounded by
	\(\Theta_p(k)\), and that of each term in
	\eqref{eq:c0-bilateral-basis-iterates} is bounded by
	\(\Theta_p(-k)\).
	There are \(i\) terms for a basis vector \(e_{i,j}\);
	summing their bounds against \(|y_p(v_{i,j})|\) gives
	\eqref{eq:c0-bilateral-block-estimates}.
	
	By \textnormal{(c)}, delete finitely many elements from each
	\(A_p\) so that
	\[
	\Theta_p(n)\leq2^{-2p},\qquad n\in A_p.
	\]
	All four conditions remain valid.
	Then
	\begin{equation}\label{eq:c0-bilateral-small-blocks}
		\|R_ny_p\|_{X_{\mathbb Z}}\leq2^{-p},
		\qquad n\in A_p,
	\end{equation}
	and, for each fixed \(p\),
	\[
	\|R_ny_p\|_{X_{\mathbb Z}}\longrightarrow0
	\qquad(n\to\infty,\ n\in A_p).
	\]
	
	Define
	\begin{equation}\label{eq:c0-bilateral-frequent-vector}
		x=\sum_{p=1}^{\infty}\sum_{n\in A_p}R_ny_p.
	\end{equation}
	To justify unconditional convergence, observe that the diagonal
	index of \(v_{i-r,j+n+r}\) is
	\[
	(i-r)+(j+n+r)=n+i+j.
	\]
	Hence every coordinate occurring in \(R_ny_p\) has its
	diagonal index in
	\[
	n+[-p+1,p+m].
	\]
	If \((p,n)\ne(q,t)\) and, for example, \(t>n\), then
	\[
	(t-q+1)-(n+p+m)
	=
	t-n-p-q-m+1>0
	\]
	by \textnormal{(b)}.
	Thus these diagonal intervals, and therefore the supports
	of distinct summands in
	\eqref{eq:c0-bilateral-frequent-vector}, are pairwise disjoint.
	
	By \eqref{eq:c0-bilateral-small-blocks}, blocks with sufficiently
	large \(p\) have uniformly small norms.
	For each of the remaining finitely many values of \(p\), the
	preceding limit shows that only finitely many blocks have norm
	greater than a given positive number.
	The norm of a finite sum of disjointly supported blocks is
	the maximum of their norms.
	Consequently the series in
	\eqref{eq:c0-bilateral-frequent-vector} converges
	unconditionally, and its weighted coordinates vanish at
	infinity. Its sum therefore belongs to \(X_{\mathbb Z}\).
	
	Fix \(p\geq1\) and \(n\in A_p\).
	Since \(R_t=S^t\) and \(BS=I\) on \(D_{\mathbb Z}\),
	\[
	B^nR_ty_q
	=
	\begin{cases}
		R_{t-n}y_q,&t>n,\\
		y_q,&t=n,\\
		B^{n-t}y_q,&t<n.
	\end{cases}
	\]
	By \textnormal{(b)}, \(t=n\), with \(t\in A_q\), can occur
	only when \(q=p\).
	For \(t>n\), \eqref{eq:c0-bilateral-block-estimates} and
	\textnormal{(d)} give
	\[
	\|B^nR_ty_q\|_{X_{\mathbb Z}}
	\leq C_q\Theta_q(t-n)
	\leq2^q2^{-p-q}
	=2^{-p}.
	\]
	For \(t<n\), the second estimate in
	\eqref{eq:c0-bilateral-block-estimates} yields
	\[
	\|B^nR_ty_q\|_{X_{\mathbb Z}}
	\leq C_q\Theta_q(-(n-t))
	=C_q\Theta_q(t-n)
	\leq2^{-p}.
	\]
	
	Each application of \(B\) decreases every surviving diagonal
	index by one.
	Thus the images under \(B^n\) of distinct blocks still have
	pairwise disjoint supports.
	Because \(B^n\) is bounded, it may be applied to the
	unconditionally convergent series
	\eqref{eq:c0-bilateral-frequent-vector}.
	It follows that
	\[
	\begin{aligned}
		\|B^nx-y_p\|_{X_{\mathbb Z}}
		&=
		\sup_{\substack{q\geq1,\ t\in A_q\\(q,t)\ne(p,n)}}
		\|B^nR_ty_q\|_{X_{\mathbb Z}}\\
		&\leq2^{-p},\qquad n\in A_p.
	\end{aligned}
	\]
	
	Let \(U\subseteq X_{\mathbb Z}\) be nonempty and open.
	Choose \(z\in U\) and \(\varepsilon>0\) such that
	\(B_{X_{\mathbb Z}}(z,\varepsilon)\subseteq U\).
	Since every tail of \((y_p)\) is dense, we can choose \(p\)
	large enough that
	\[
	\|y_p-z\|_{X_{\mathbb Z}}<\varepsilon/2,
	\qquad
	2^{1-p}<\varepsilon/2.
	\]
	Then \(B_{X_{\mathbb Z}}(y_p,2^{1-p})\subseteq U\), and
	\[
	A_p\subseteq
	\{n\in\mathbb N_0:B^nx\in U\}.
	\]
	Condition \textnormal{(a)} makes this return set have positive
	\(\operatorname{dens}_*\).
	Hence \(x\) is frequently hypercyclic in the lower-density case
	and upper frequently hypercyclic in the upper-density case.
\end{proof}

\subsection{Unilateral lattice on weighted \(c_0\)-spaces}

We now turn to unilateral lattice graphs. The corresponding
characterization follows the pattern of
\cite[Theorem~13]{BR}.

Let
\[
V_m=\{v_{i,j}:1\leq i\leq m,\ j\in\mathbb N\},
\qquad \mathbb N=\{1,2,\ldots\}.
\]
Let \(\mu=(\mu_{i,j})_{v_{i,j}\in V_m}\) be a family of
nonzero scalars, and consider
\[
X=c_0(V_m,\mu),
\qquad
\|f\|_X=\sup_{v_{i,j}\in V_m}|\mu_{i,j}f(v_{i,j})|,
\]
where the weighted coordinates \(\mu_{i,j}f(v_{i,j})\)
vanish at infinity. Suppose that
\[
(Bf)(v_{i,j})=f(v_{i,j+1})+f(v_{i+1,j}),
\qquad f(v_{m+1,j})=0,
\]
defines a bounded operator on \(X\).
Write \(e_{i,j}\) for the coordinate vector at \(v_{i,j}\).
For each \(p\in\mathbb N\), set
\[
I_p=\{1,\ldots,p+m\},
\qquad
J_p=\{1,\ldots,p+2m\},
\qquad
g_p=\sum_{j\in J_p}e_{m,j}.
\]

\begin{lemma}\label{lem:c0-unilateral-window-lower-bounds}
	Let \(p\in\mathbb N\), \(a>0\), and \(d\in\mathbb N\) with \(d\geq2m\).
	Assume that
	\[
	0<\delta\leq\frac{\gamma_ma}{m}.
	\]
	If \(y\in X\) satisfies
	\[
	|(B^dy-ag_p)(v_{i,j})|\leq\delta,
	\qquad 1\leq i\leq m,\quad j\in J_p,
	\]
	then
	\[
	|y(v_{i,j+m-i+d})|
	\geq\gamma_ma\,d^{m-i},
	\qquad 1\leq i\leq m,\quad j\in I_p.
	\]
\end{lemma}

\begin{proof}
	Fix \(1\leq i\leq m\), put \(\ell=m-i\), and let
	\(j\in I_p\). Finite triangular inversion gives
	\[
	y(v_{i,j+\ell+d})
	=
	\sum_{r=0}^{\ell}
	(-1)^r\binom{d+r-1}{r}
	(B^dy)(v_{i+r,j+\ell-r}).
	\]
	Indeed, substituting the coordinate formula for \(B^d\)
	reduces this identity to the coefficient identity
	\[
	(1+z)^{-d}(1+z)^d=1.
	\]
	All coordinates on the right lie in the window \(J_p\), since
	\(1\leq j+\ell-r\leq p+2m\). Only the term \(r=\ell\)
	has a nonzero contribution from \(ag_p\). Consequently,
	\[
	\left|
	y(v_{i,j+\ell+d})
	-(-1)^\ell a\binom{d+\ell-1}{\ell}
	\right|
	\leq
	\delta\sum_{r=0}^{\ell}\binom{d+r-1}{r}
	\leq m\delta d^\ell.
	\]
	Here \(\binom{d+r-1}{r}\leq d^r\leq d^\ell\) for
	\(0\leq r\leq\ell\). Moreover,
	\[
	\binom{d+\ell-1}{\ell}
	\geq\frac{d^\ell}{\ell!}
	\geq2\gamma_md^\ell.
	\]
	It follows that
	\[
	|y(v_{i,j+m-i+d})|
	\geq(2\gamma_ma-m\delta)d^{m-i}
	\geq\gamma_ma\,d^{m-i},
	\]
	as required.
\end{proof}

\begin{theorem}\label{thm:c0-unilateral-frequent-hypercyclicity}
	Let \(B\) be the bounded backward shift on
	\(X=c_0(V_m,\mu)\) defined above.
	Then \(B\) is frequently hypercyclic
	\textup{(respectively, upper frequently hypercyclic)}
	if and only if there exist sets
	\[
	A_p\subseteq\mathbb N,\qquad p\in\mathbb N,
	\]
	satisfying the following conditions:
	\begin{enumerate}
		\item[\textnormal{(a)}]
		For every \(p\geq1\),
		\[
		\underline{\operatorname{dens}}(A_p)>0
		\qquad
		\textup{(respectively,
			\(\overline{\operatorname{dens}}(A_p)>0\)).}
		\]
		\item[\textnormal{(b)}]
		Whenever \(n\in A_p\), \(t\in A_q\), and
		\((p,n)\ne(q,t)\),
		\[
		|n-t|>p+q+4m.
		\]
		\item[\textnormal{(c)}]
		For every \(p\geq1\),
		\[
		\lim_{\substack{n\to\infty\\n\in A_p}}
		\max_{\substack{1\leq i\leq m\\j\in I_p}}
		(1+n)^{m-i}|\mu_{i,j+n}|=0.
		\]
		\item[\textnormal{(d)}]
		For every \(p,q\geq1\), \(n\in A_p\), and \(t\in A_q\)
		with \(t>n\),
		\[
		\max_{\substack{1\leq i\leq m\\j\in I_q}}
		(1+t-n)^{m-i}|\mu_{i,j+t-n}|
		\leq2^{-p-q}.
		\]
	\end{enumerate}
\end{theorem}

\begin{proof}
	The proof follows the construction in
	Theorem~\ref{thm:c0-bilateral-frequent-hypercyclicity},
	with the unilateral modifications described below.
	Write \(\operatorname{dens}_*\) for the relevant lower or upper
	density, and put
	\[
	\Theta_p(k)=
	\max_{\substack{1\leq i\leq m\\j\in I_p}}
	(1+k)^{m-i}|\mu_{i,j+k}|,\qquad k\geq1.
	\]
	
	\smallskip
	\noindent\emph{Necessity.}
	Let \(x\) be a corresponding hypercyclic vector. Boundedness of
	\(B\) gives
	\[
	|\mu_{i,j}|\leq C|\mu_{i,j+1}|,\qquad
	C=\max\{1,\|B\|\}.
	\]
	Set \(H_m=2^{m-1}C^{m-1}/\gamma_m\) and
	\(\mu_p^*=\min_{1\leq i\leq m,\ j\in J_p}|\mu_{i,j}|\).
	As in the bilateral proof, choose
	\(U_p=B_X(a_pg_p,\rho_p)\) recursively so that
	\begin{equation}\label{eq:c0-unilateral-target-parameters}
		a_p\geq H_m2^p,\qquad
		0<\rho_p<
		\min\left\{2^{-p},\frac{\gamma_ma_p\mu_p^*}{m},
		\frac{a_p\|g_p\|_X}{2}\right\},
	\end{equation}
	and
	\begin{equation}\label{eq:c0-unilateral-target-separation}
		B^dU_p\cap U_q=B^dU_q\cap U_p=\varnothing,
		\qquad p<q,\quad 0\leq d\leq p+q+4m.
	\end{equation}
	The only additional case in that recursion is \(B^dg_q=0\).
	Then the second center distance is \(a_p\|g_p\|_X>\rho_p\),
	so decreasing \(\rho_q\) still gives the required separation.
	For \(H_p=\{n\in\mathbb N:B^nx\in U_p\}\), retain every
	\((2p+4m+1)\)-st element and discard finitely many initial
	elements to obtain \(A_p\subseteq[2m,\infty)\).
	The same counting and separation arguments prove
	\textnormal{(a)} and \textnormal{(b)}.
	
	Fix \(n\in A_p\), \(t\in A_q\), \(t>n\), and write
	\(d=t-n\). The return at \(t\) permits the use of
	Lemma~\ref{lem:c0-unilateral-window-lower-bounds}, giving
	\[
	|(B^nx)(v_{i,j+m-i+d})|\geq\gamma_ma_qd^{m-i},
	\qquad 1\leq i\leq m,\quad j\in I_q.
	\]
	These coordinates lie outside \(\operatorname{supp}(g_p)\)
	by \textnormal{(b)}. The return at \(n\), together with
	\[
	|\mu_{i,j+d}|\leq C^{m-i}|\mu_{i,j+m-i+d}|,
	\qquad (1+d)^{m-i}\leq2^{m-1}d^{m-i},
	\]
	therefore yields
	\begin{equation}\label{eq:c0-unilateral-positive-difference-control}
		\Theta_q(t-n)\leq H_m\frac{\rho_p}{a_q}\leq2^{-p-q}.
	\end{equation}
	This proves \textnormal{(d)}. Applying the same lemma with
	\(y=x\), \(d=n\in A_p\), and \(a=a_p\), we similarly obtain
	\[
	\Theta_p(n)\leq\frac{H_m}{a_p}
	\max_{\substack{1\leq i\leq m\\j\in I_p}}
	|\mu_{i,j+m-i+n}x(v_{i,j+m-i+n})|\longrightarrow0.
	\]
	Here the finite window moves to infinity and \(x\in X\).
	Thus \textnormal{(c)} also holds.
	
	\smallskip
	\noindent\emph{Sufficiency.}
	Choose, as in the bilateral proof, a sequence
	\((y_p)\subseteq D=c_{00}(V_m)\), every tail of which is dense
	in \(X\), with support in \(1\leq j\leq p\) and
	\begin{equation}\label{eq:c0-unilateral-dense-target-bound}
		C_p=\sum_{v_{i,j}\in\operatorname{supp}(y_p)}
		i|y_p(v_{i,j})|\leq2^p.
	\end{equation}
	Define
	\[
	Se_{i,j}=\sum_{r=0}^{i-1}(-1)^r e_{i-r,j+1+r},
	\qquad R_k=S^k.
	\]
	With coordinate vectors outside \(V_m\) interpreted as zero,
	the same finite formulas for \(S^k\) and \(B^k\) apply.
	In particular, \(BS=I\) on \(D\), and
	\begin{equation}\label{eq:c0-unilateral-block-estimates}
		\|R_ky_p\|_X\leq C_p\Theta_p(k).
	\end{equation}
	By \textnormal{(c)}, finite deletions from each \(A_p\) give
	\[
	\|R_ny_p\|_X\leq2^{-p}\quad(n\in A_p),\qquad
	\|R_ny_p\|_X\longrightarrow0
	\quad(n\to\infty,\ n\in A_p)
	\]
	for each fixed \(p\). Define
	\begin{equation}\label{eq:c0-unilateral-frequent-vector}
		x=\sum_{p\geq1}\sum_{n\in A_p}R_ny_p.
	\end{equation}
	The blocks have diagonal indices in \(n+[2,p+m]\).
	These intervals are pairwise disjoint by \textnormal{(b)};
	the preceding bounds therefore give unconditional convergence
	in \(X\), by the same disjoint-block argument as before.
	
	Fix \(n\in A_p\). For \(t\in A_q\) with \(t>n\),
	\(B^nR_ty_q=R_{t-n}y_q\), and \textnormal{(d)} gives
	\[
	\|B^nR_ty_q\|_X\leq C_q\Theta_q(t-n)\leq2^{-p}.
	\]
	The decisive unilateral simplification is that, if \(t<n\),
	then \(d=n-t>q+m\) by \textnormal{(b)}. Every term of
	\(B^dy_q\) has second index
	\[
	j-d+r\leq q-d+m-1<1,
	\]
	so \(B^nR_ty_q=B^{n-t}y_q=0\).
	Moreover, \(t=n\) occurs only for \(q=p\), and
	\(B^nR_ny_p=y_p\). Since \(B^n\) shifts every surviving
	diagonal index by \(-n\), the remaining blocks still have
	disjoint supports. Consequently,
	\[
	\|B^nx-y_p\|_X\leq2^{-p},\qquad n\in A_p.
	\]
	For every nonempty open \(U\subseteq X\), density of every
	tail of \((y_p)\) provides \(p\) with
	\(B_X(y_p,2^{1-p})\subseteq U\).
	Its return set contains \(A_p\), which has positive
	\(\operatorname{dens}_*\) by \textnormal{(a)}.
	This proves both characterizations.
\end{proof}

\begin{remark}
	The density alternatives in
	Theorems~\ref{thm:c0-bilateral-frequent-hypercyclicity} and
	\ref{thm:c0-unilateral-frequent-hypercyclicity} give separate
	characterizations; they do not assert that frequent and upper
	frequent hypercyclicity are equivalent.
	The finite windows retain the coordinate shifts arising from
	the triangular structure of the lattice, while the factors
	\((1+|k|)^{m-i}\) account for the corresponding polynomial
	growth.
\end{remark}

\subsection{Coupling and width-dependent phenomena}

The following construction shows that the coupling between rows can
destroy frequent hypercyclicity or chaos even when the uncoupled
row shifts are mixing, frequently hypercyclic and chaotic.

\begin{lemma}\label{lem:two-row-coupling}
	Let \((\nu_j)_{j\geq1}\) be positive and satisfy
	\[
	0<\nu_j\leq1,
	\qquad
	C=\max\left\{1,\sup_{j\geq1}\frac{\nu_j}{\nu_{j+1}}\right\}
	<\infty.
	\]
	Let \(T_\nu\) be the backward shift
	\[
	(T_\nu g)(j)=g(j+1)
	\]
	on \(c_0(\mathbb N,\nu)\). Put
	\[
	\rho_j=\frac{\nu_j}{j+1},
	\qquad
	\mu_{1,j}=\mu_{2,j}=\rho_j,
	\]
	and let \(B\) be the backward shift on
	\[
	X=c_0(V_2,\mu).
	\]
	Under the identification
	\[
	X=c_0(\mathbb N,\rho)\oplus_\infty c_0(\mathbb N,\rho),
	\]
	write
	\[
	R(f_1,f_2)=(T_\rho f_1,T_\rho f_2),
	\qquad
	N(f_1,f_2)=(f_2,0).
	\]
	Then \(B=R+N\), \(RN=NR\), and \(N^2=0\). Moreover:
	\begin{enumerate}
		\item[\textnormal{(i)}]
		\(R\) is mixing, frequently hypercyclic and chaotic;
		
		\item[\textnormal{(ii)}]
		\(B\) is frequently hypercyclic, respectively upper frequently
		hypercyclic, if and only if \(T_\nu\) has the corresponding
		property;
		
		\item[\textnormal{(iii)}]
		if \(\nu_j\) does not tend to zero, then \(B\) is not chaotic.
	\end{enumerate}
\end{lemma}

\begin{proof}
	Since
	\[
	\frac{\rho_j}{\rho_{j+1}}
	=
	\frac{\nu_j}{\nu_{j+1}}\frac{j+2}{j+1}
	\leq2C,
	\]
	the operators \(T_\rho\), \(R\), and \(B\) are bounded. The
	identities involving \(R\) and \(N\) follow directly from their
	definitions.
	
	Since \(\rho_j\leq(j+1)^{-1}\), we have \(\rho_j\to0\).
	Let \(S e_j=e_{j+1}\) on finitely supported sequences.
	For every such sequence \(g\), \(T_\rho^n g=0\) for all
	sufficiently large \(n\), and \(S^n g\to0\).
	Applying this construction in both components shows that \(R\)
	is mixing.
	
	For each coordinate vector \(e_j\), the series
	\[
	\sum_{n=0}^{\infty}S^n e_j
	\]
	converges unconditionally in \(c_0(\mathbb N,\rho)\), because its
	terms have disjoint supports and \(\rho_{j+n}\to0\).
	By linearity, the same holds for every finitely supported vector.
	The Frequent Hypercyclicity Criterion, applied in both components,
	therefore shows that \(R\) is frequently hypercyclic.
	Finally, periodic extensions of finitely supported sequences
	approximate them in the weighted norm, since \(\rho_j\to0\).
	Thus the periodic points of \(R\) are dense, and \(R\) is chaotic.
	
	For \textnormal{(ii)}, observe that, for \(p,k\geq1\) and
	\(1\leq j\leq p\),
	\[
	\frac{\nu_{j+k}}{p+1}
	\leq
	\max_{1\leq i\leq2}
	(1+k)^{2-i}\mu_{i,j+k}
	=
	\frac{1+k}{1+j+k}\nu_{j+k}
	\leq
	\nu_{j+k}.
	\]
	Apply the preceding \(c_0\)-characterization with \(m=1\) and
	\(m=2\). These inequalities identify the convergence conditions
	and compare the conditions on differences of return times.
	Replacing the witnessing sets \(A_p\) by \(A_{2p+8}\), in either
	direction, absorbs the factors \(p+1\) and the different separation
	requirements. This preserves positive lower density, respectively
	positive upper density. Hence \(B\) and \(T_\nu\) have the
	corresponding frequent hypercyclicity property.
	
	To prove \textnormal{(iii)}, suppose that \(B^k f=f\) for some
	\(k\geq1\), where \(f=(f_1,f_2)\in X\). The coordinate formula gives
	\[
	f_2(j+k)=f_2(j),
	\qquad
	f_1(j+k)=f_1(j)-k f_2(j-1),
	\qquad j\geq2.
	\]
	If \(f_2(r)\ne0\) for some \(r\geq1\), put \(j=r+1\).
	Iteration yields
	\[
	f_1(j+lk)=f_1(j)-lk f_2(r),
	\qquad l\geq0.
	\]
	Since \(f\in X\),
	\[
	\frac{\nu_{j+lk}}{1+j+lk}
	\left|f_1(j)-lk f_2(r)\right|
	\longrightarrow0.
	\]
	The factor
	\[
	\frac{\left|f_1(j)-lk f_2(r)\right|}{1+j+lk}
	\]
	tends to \(|f_2(r)|>0\), so \(\nu_{j+lk}\to0\).
	
	For every sufficiently large integer \(s\), choose \(l\) such that
	\[
	s\leq j+lk<s+k.
	\]
	The adjacent-weight comparison then gives
	\[
	\nu_s\leq C^k\nu_{j+lk},
	\]
	and consequently \(\nu_s\to0\), a contradiction.
	Thus every periodic point of \(B\) has second component zero.
	Its periodic points lie in the proper closed subspace
	\[
	c_0(\mathbb N,\rho)\oplus\{0\},
	\]
	so \(B\) is not chaotic.
\end{proof}

\begin{example}\label{ex:c0-coupling-separations}
	There exist bounded backward shifts on a two-row unilateral lattice
	with the following properties:
	\begin{enumerate}
		\item[\textnormal{(i)}]
		\(B\) is upper frequently hypercyclic but not frequently
		hypercyclic;
		
		\item[\textnormal{(ii)}]
		\(B\) is frequently hypercyclic but not chaotic.
	\end{enumerate}
	In both cases, the uncoupled row shifts are mixing, frequently
	hypercyclic and chaotic.
	
	For \textnormal{(i)}, let \((w_n)_{n\geq1}\) be the weight sequence
	constructed in \cite[Section~5]{BR}, whose shift on
	\(c_0(\mathbb N_0)\) is upper frequently hypercyclic but not
	frequently hypercyclic. Set
	\[
	\nu_1=1,
	\qquad
	\nu_j=\biggl(\prod_{s=1}^{j-1}w_s\biggr)^{-1},
	\qquad j\geq2.
	\]
	The construction in \cite{BR} gives
	\[
	\prod_{s=1}^{n}w_s\geq1,
	\qquad
	0<w_n\leq2.
	\]
	Hence \(0<\nu_j\leq1\) and \(\nu_j/\nu_{j+1}\leq2\).
	The isometry
	\[
	(Ug)_n=\nu_{n+1}g(n+1),
	\qquad n\in\mathbb N_0,
	\]
	conjugates \(T_\nu\) to the classical shift with weights \(w_n\).
	Define
	\[
	\mu_{1,j}=\mu_{2,j}
	=
	\frac{1}{(j+1)\prod_{s=1}^{j-1}w_s},
	\qquad j\geq1,
	\]
	where the empty product is \(1\).
	Lemma~\ref{lem:two-row-coupling} gives the required example.
	
	For \textnormal{(ii)}, take the non-mixing frequently hypercyclic
	scalar shift of Bayart and Grivaux, recalled in
	\cite[Section~1]{BR}, and write it as \(T_\eta\) on
	\(c_0(\mathbb N,\eta)\), with \(\eta_j>0\).
	Since this shift is not mixing, \(\eta_j\) does not tend to zero.
	Put
	\[
	\nu_j=\min\{1,\eta_j\},
	\qquad
	\mu_{1,j}=\mu_{2,j}=\frac{\nu_j}{j+1}.
	\]
	The boundedness of \(T_\eta\) implies
	\[
	\sup_{j\geq1}\frac{\nu_j}{\nu_{j+1}}<\infty.
	\]
	Moreover, the identity map
	\[
	c_0(\mathbb N,\eta)\longrightarrow c_0(\mathbb N,\nu)
	\]
	is continuous, has dense range, and intertwines the shifts.
	Thus \(T_\nu\) is frequently hypercyclic.
	Since \(\nu_j\) does not tend to zero,
	Lemma~\ref{lem:two-row-coupling} shows that the resulting lattice
	shift is frequently hypercyclic but not chaotic.
\end{example}

\begin{remark}
	These examples also give arbitrarily small commuting nilpotent
	perturbations that destroy frequent hypercyclicity or chaos.
	Indeed, on the corresponding space \(X\), put
	\[
	B_\varepsilon=R+\varepsilon N,
	\qquad \varepsilon>0.
	\]
	For
	\[
	D_\varepsilon(f_1,f_2)=(\varepsilon f_1,f_2),
	\]
	we have
	\[
	B_\varepsilon=D_\varepsilon B D_\varepsilon^{-1},
	\qquad
	\|B_\varepsilon-R\|=\varepsilon.
	\]
	Hence every \(B_\varepsilon\) has the same dynamical properties
	as \(B\), whereas \(R\) is mixing, frequently hypercyclic and
	chaotic.
\end{remark}
The following construction combines the difference-set method for
scalar weighted shifts with weights adapted to the polynomial path
growth of lattice graphs.
A single row weight is used for every finite width, and all uncoupled
row shifts remain mixing, frequently hypercyclic and chaotic.
As the width increases, the coupled shift is frequently hypercyclic
in width one, upper frequently hypercyclic but not frequently
hypercyclic in width two, and not hypercyclic in any larger finite
width.
\begin{example}\label{ex:c0-width-dependent-dynamics}
	Set
	\[
	N_0=0,\qquad N_r=2^{2^{r+4}},\qquad b_p=2^{10p},
	\qquad J_r=[N_r-2N_{r-1},\,2N_r+r+2].
	\]
	For \(j\geq0\), define
	\[
	H_r(j)=\bigl(4r-\operatorname{dist}(j,J_r)\bigr)_+,
	\qquad
	P_p(j)=\bigl(8p-\operatorname{dist}(j,b_p\mathbb N)\bigr)_+,
	\]
	\[
	\varphi(j)=\max\bigl(\{0\}\cup\{H_r(j):r\geq1\}
	\cup\{P_p(j):p\geq1\}\bigr),
	\]
	where \(a_+=\max\{a,0\}\) and \(\mathbb N=\{1,2,\ldots\}\).
	Put
	\[
	\eta_j=\max\left\{2^{-\varphi(j)},\frac1{j+1}\right\},\qquad
	\rho_j=\frac{\eta_j}{j+1},\qquad
	\mu^{(m)}_{i,j}=\rho_j.
	\]
	Let \(B_m\) be the backward shift on
	\(X_m=c_0(V_m,\mu^{(m)})\). Then
	\begin{enumerate}
		\item[\textnormal{(i)}]
		\(B_1\) is mixing, frequently hypercyclic and chaotic;
		\item[\textnormal{(ii)}]
		\(B_2\) is upper frequently hypercyclic but not frequently
		hypercyclic;
		\item[\textnormal{(iii)}]
		\(B_m\) is not hypercyclic for every \(m\geq3\).
	\end{enumerate}
	For every finite \(m\), the direct sum \(R_m\) of the horizontal
	row shifts is mixing, frequently hypercyclic and chaotic.
\end{example}

\begin{proof}
	The maximum defining \(\varphi\) is locally finite: the left endpoints
	of the supports of \(H_r\) tend to infinity, and
	\(P_p\) vanishes on \([0,Q]\) whenever \(b_p-8p>Q\).
	Since all these functions are \(1\)-Lipschitz,
	\[
	|\varphi(j+1)-\varphi(j)|\leq1,\qquad
	\frac12\leq\frac{\eta_j}{\eta_{j+1}}\leq2,\qquad
	\frac1{(j+1)^2}\leq\rho_j\leq\frac1{j+1},\qquad
	\frac{\rho_j}{\rho_{j+1}}\leq4.
	\]
	Thus all the operators are bounded. Since \(\rho_j\to0\), the
	horizontal shifts and their finite direct sums are mixing,
	satisfy the Frequent Hypercyclicity Criterion, and have dense
	periodic points. This proves \textnormal{(i)} and the assertion
	about \(R_m\).
	
	To prove upper frequent hypercyclicity of \(B_2\), set
	\[
	\ell(r)=1+v_2(r),\qquad
	A_p=\bigcup_{\ell(r)=p}
	\bigl([N_r,2N_r]\cap b_p\mathbb N\bigr),
	\]
	where \(v_2(r)\) is the exponent of \(2\) in \(r\).
	Each label \(p\) occurs infinitely often, and counting multiples
	of \(b_p\) gives
	\[
	\overline{\operatorname{dens}}(A_p)\geq\frac1{2b_p}>0.
	\]
	Distinct times in the same interval \([N_r,2N_r]\) have the
	same label \(p\) and differ by at least \(b_p>2p+8\).
	If the later time is in interval \(r\) and the earlier time
	in a smaller interval, then
	\[
	t-n\geq N_r-2N_{r-1}\geq N_r/2>p+q+8.
	\]
	Hence the required separation holds. For \(n\in A_p\cap[N_r,2N_r]\),
	we have \(p\leq r\), and therefore
	\[
	\max_{0\leq c\leq p+2}\eta_{n+c}
	\leq\max\{2^{-4r},(N_r+1)^{-1}\}\longrightarrow0.
	\]
	Now let \(n\in A_p\), \(t\in A_q\), and \(d=t-n>0\).
	If both times belong to the same interval, then \(p=q\) and
	\(d\in b_p\mathbb N\), so for \(0\leq c\leq p+2\),
	\[
	\varphi(d+c)\geq8p-c\geq2p,\qquad d\geq b_p\geq2^{2p}.
	\]
	If the later time belongs to interval \(r\) and the earlier
	time to a smaller interval, then
	\[
	d+c\in J_r\quad(0\leq c\leq q+2),\qquad
	\varphi(d+c)\geq4r\geq p+q,\qquad d\geq2^{p+q}.
	\]
	In either case,
	\[
	\max_{0\leq c\leq q+2}\eta_{t-n+c}\leq2^{-p-q}.
	\]
	Since \((1+k)\rho_{j+k}\leq\eta_{j+k}\) for \(j\geq1\),
	these estimates verify all four conditions of
	Theorem~\ref{thm:c0-unilateral-frequent-hypercyclicity}
	with \(m=2\) and upper density. Thus \(B_2\) is upper
	frequently hypercyclic.
	
	To exclude frequent hypercyclicity, put
	\[
	Q_r=N_r/2,\qquad F_M=\{j\geq0:\varphi(j)\geq M\},\qquad
	p_M=\lceil M/8\rceil.
	\]
	On \([0,Q_r]\), all \(H_s\) with \(s\geq r\) vanish, and
	those with \(s<r\) are supported in
	\([0,2N_{r-1}+5r+2]\).
	A periodic peak contributing to \(F_M\) must have
	\(p\geq p_M\); at most \(Q_r/b_p+1\) of its centers can
	contribute, each covering at most \(16p+1\) integers.
	Only \(p\leq\log_2(2Q_r)/10\) can occur. Thus
	\begin{align*}
		\#(F_M\cap[0,Q_r])
		&\leq O(N_{r-1}+r)
		+Q_r\sum_{p\geq p_M}\frac{16p+1}{2^{10p}}\\
		&\quad+O\bigl((\log Q_r)^2\bigr).
	\end{align*}
	Dividing by \(Q_r\) and letting \(r\to\infty\) yields
	\[
	\underline{\operatorname{dens}}(F_M)
	\leq\sum_{p\geq p_M}\frac{16p+1}{2^{10p}}
	\longrightarrow0\qquad(M\to\infty).
	\]
	Thus no set of positive lower density can satisfy
	\(\eta_j\to0\) along its elements.
	
	For \(f\in X_2\), consider returns to
	\[
	U=B_{X_2}(e_{2,1},\delta),\qquad
	\delta=\tfrac14\min\{\rho_1,\rho_2\}.
	\]
	If \(B_2^nf\in U\), then
	\[
	|f_2(n+1)-1|<\tfrac14,\qquad
	|f_1(n+2)+nf_2(n+1)|<\tfrac14,
	\]
	so \(|f_1(n+2)|\geq n/2\) for \(n\geq1\).
	Since \(f\in X_2\), along these return times
	\[
	n\rho_{n+2}\leq2\rho_{n+2}|f_1(n+2)|\longrightarrow0,
	\qquad
	\eta_{n+2}=\frac{n+3}{n}\,n\rho_{n+2}\longrightarrow0.
	\]
	Their lower density must therefore be zero, proving
	\textnormal{(ii)}.
	
	For \(m\geq3\), let \(E\) be the matrix with ones immediately
	above the diagonal and zeros elsewhere. Set
	\[
	z_i=f_i(n+m-i+1),\qquad
	y_i=(B_m^nf)_i(m-i+1).
	\]
	The binomial formula gives \(y=(I+E)^nz\), and hence
	\[
	f_1(n+m)=\sum_{k=0}^{m-1}(-1)^k
	\binom{n+k-1}{k}y_{1+k}.
	\]
	In a sufficiently small fixed neighborhood of \(e_{m,1}\),
	we have \(|y_m-1|<1/4\) and \(|y_i|<1/4\) for \(i<m\).
	Thus, for all sufficiently large return times,
	\[
	\rho_{n+m}|f_1(n+m)|
	\geq\frac1{2(n+m+1)^2}\binom{n+m-2}{m-1}.
	\]
	The right-hand side tends to \(1/4\) when \(m=3\) and to
	infinity when \(m>3\), contradicting \(f\in X_m\).
	No orbit can return to this neighborhood infinitely often,
	which proves \textnormal{(iii)}.
\end{proof}

\section*{Declarations}

\noindent\textbf{Author Contributions.}
All authors contributed to the research and to the preparation of the
manuscript. All authors read and approved the final manuscript.

\medskip
\noindent\textbf{Conflict of Interest.}
The authors declare no competing interests with the journal's editors, reviewers, or readers.

\medskip
\noindent\textbf{Funding.}
This work was supported by  the National Natural Science Foundation of
China (Grant Nos. 12571088) and  the Natural Science Foundation of Henan  (No.252300420341).

\medskip
\noindent\textbf{Data Availability Statement.}
No datasets were generated or analyzed in this theoretical study.

\end{document}